\documentclass[10pt,a4paper]{amsart}
\usepackage{lmodern}
\usepackage[T1]{fontenc}
\usepackage[utf8]{inputenc}
\usepackage{xcolor}
\usepackage{mathtools}
\usepackage{enumitem}
\usepackage{amstext}
\usepackage{amsthm}
\usepackage{amssymb}
\usepackage{esint}
\usepackage{microtype}
\usepackage[bookmarks=false,
 breaklinks=false,pdfborder={0 0 1},backref=false,colorlinks=true]
 {hyperref}
\hypersetup{
 linkcolor=black,citecolor=black,urlcolor=black}

\makeatletter

\pdfpageheight\paperheight
\pdfpagewidth\paperwidth

\numberwithin{equation}{section}
\numberwithin{figure}{section}

\newtheorem{theorem}{Theorem}[section]
\newtheorem{proposition}[theorem]{Proposition}\newtheorem{lemma}[theorem]{Lemma}\newtheorem{corollary}[theorem]{Corollary}\theoremstyle{definition}
\newtheorem{example}[theorem]{Example}\theoremstyle{remark}
\newtheorem{remark}[theorem]{Remark}
\newtheorem*{remark*}{Remark}

\newcommand{\D}{\mathcal D}
\newcommand{\T}{\mathcal S}
\newcommand{\Q}{\mathcal Q}
\newcommand{\J}{\mathfrak J}
\newcommand{\R}{\mathbb R}
\newcommand{\N}{\mathbb N}
\newcommand{\e}{\mathrm{e}}
\NewCommandCopy{\forestdotaccent}{\d}
\renewcommand*{\d}{\ifmmode\,\mathrm{d}\else\expandafter\forestdotaccent\fi}
\newcommand{\1}{\mathbf 1}
\newcommand{\uh}{\underline h}
\newcommand{\oh}{\overline h}
\newcommand{\Zp}{\mathcal Z^{+}}
\newcommand{\Zm}{\mathcal Z^{-}}
\newcommand{\uF}{\underline F}

\makeatother

\theoremstyle{plain}

\providecommand{\theoremname}{Theorem}

\begin{document}
\title[Lower partition entropies]{Lower partition entropies and generalised adaptive approximations}
\author{Marc Kesseböhmer}
\address{Institute for Dynamical Systems, Faculty 3 -- Mathematics and Computer
Science, University of Bremen, Bibliothekstr.\ 5, 28359 Bremen, Germany}
\email{mhk@uni-bremen.de}
\author{Aljoscha Niemann}
\address{Institute for Dynamical Systems, Faculty 3 -- Mathematics and Computer
Science, University of Bremen, Bibliothekstr.\ 5, 28359 Bremen, Germany}
\email{niemann1@uni-bremen.de}
\date{\today}
\begin{abstract}
Let $\mathfrak{J}\ge0$ be a nonzero monotone set function on a dyadic forest.
Assume that its values vanish uniformly with the side length and that
each cube of positive value has a child of positive value. For large
$x$, let $H(x)$ count the edges along which $\mathfrak{J}$ drops below $1/x$.
On the full tree this is the minimum cardinality of a dyadic partition
with all values below $1/x$. The lower and upper logarithmic growth
orders of $H$ are the partition entropies. Under uniform power decay
in the side length, they equal the corresponding orders of the maximal
superlevel count, the largest number of cubes $Q$ in one generation
with $\mathfrak{J}(Q)\ge 1/x$.
The values on roots and branching points determine both entropies.
With the stopping weights as multiplicities, their superlevel count is
$H$ and their decreasing rearrangement gives the optimal residual errors. The
upper and lower entropies are the respective abscissae of convergence of
the Mellin transforms of $H$ and $1/H$. A reciprocal
Tauberian theorem gives a sufficient condition for exact power asymptotics.
\end{abstract}

\maketitle

\section{Introduction}\label{sec:introduction}

In generalised adaptive approximation, one considers a nonnegative set
function $\J$ on the dyadic cubes that is monotone under inclusion and
tends uniformly to zero with the side length.
For $0<\varepsilon<\J([0,1]^d)$, subdivide each dyadic cube $Q$ with
$\J(Q)\ge\varepsilon$. The terminal cubes form the coarsest dyadic
partition $\mathcal P$ with $\max_{Q\in\mathcal P}\J(Q)<\varepsilon$
\cite[\S1.3, Lemmas~1.2--1.3]{KNadaptive}. Its cardinality is
$H(1/\varepsilon)$. For $n\ge1$, minimization over finite dyadic
partitions $\mathcal P$ of the unit cube gives
\[
 \gamma_n:=\min_{\#\mathcal P\le n}\max_{Q\in\mathcal P}\J(Q),
 \qquad H(1/\varepsilon)\le n\ \Longleftrightarrow\ \gamma_n<\varepsilon.
\]
Birman and Solomyak used local indicators of the form $|Q|^a\Phi(Q)$,
where $a>0$, $|Q|$ is volume and $\Phi$ is superadditive over cube
partitions. Their refinement rule and the resulting error bound appear
in \cite[\S2, equation~(2.2) and Theorem~2.1]{BirmanSolomyak67}.
DeVore and Yu \cite[\S2, p.~626]{DeVoreYu90} used the error of best
local polynomial approximation in $L^q(Q)$ to decide which dyadic cubes
to subdivide. DeVore \cite[\S3.3]{DeVore98} discusses the choice of local
error estimators for piecewise constant approximation. For a tree whose
error is the sum of the local errors over its leaves, Binev and DeVore
\cite[equation~(3.5) and Theorem~5.2]{BinevDeVore04} gave a linear-time
algorithm for constructing near-best trees under a subadditivity assumption.

Our approach to partition entropy grew out of our work on higher-dimensional
Kreĭn--Feller operators \cite{KNhigher}, where the number of terminal cubes
provides estimates for the eigenvalue counting function.
The upper partition function determines the upper partition entropy under
the hypotheses of \cite[Theorem~1.4]{KNadaptive}. Two functionals with the
same upper partition function can have different lower partition entropies.
Even convergence of the critical exponents of the individual generations
does not ensure that the two partition entropies coincide.

Under a positive $L^\infty$-dimension hypothesis, we characterize the lower
partition entropy by maximizing a superlevel count over all generations at
each threshold. We also identify which cube values
determine the stopping count on a general dyadic forest, and use their
multiplicities to solve an optimal residual-error problem. A second part
of the paper concerns exact power asymptotics. A quantitative relation
between the Mellin transforms of $H$ and $1/H$ yields an integrability
criterion for $H(x)\sim Cx^h$.

\subsection{Dyadic forests and stopping counts}

For $d\in\N$ and $n\ge0$, let $\D_n$ be the dyadic partition of
$\Q=[0,1]^d$ into cubes of side length $2^{-n}$. Coordinate intervals
are closed on the left and open on the right, with $1$ included in the
last interval. Write $\D=\bigcup_{n\ge0}\D_n$ and $\ell(Q)=2^{-n}$ for
$Q\in\D_n$. Each $Q\ne\Q$ has a unique parent $\widehat Q$ in the
preceding generation. With edges joining each cube to its $2^d$ children,
$\D$ is a tree rooted at $\Q$.

A subfamily $\T\subseteq\D$, with $\T_n:=\T\cap\D_n$, inherits the edges
with both endpoints in $\T$ and thus forms a \emph{forest}. A \emph{chain}
follows consecutive parent--child edges. Each component has a unique
\emph{root}, the cube with no parent in $\T$.

Let $\J:\T\to[0,\infty)$ be nonzero. We denote the set of roots by
$\T^0$ and the family of \emph{positive cubes} by
$\T^+:=\{Q\in\T:\J(Q)>0\}$. For $\mathcal A\subseteq\T$, let
$c_{\mathcal A}(Q)$ denote the number of children of $Q$ in $\mathcal A$.
We write $c(Q):=c_{\T}(Q)$ and call $Q\in\T$ a \emph{branching point}
if $c(Q)\ge2$. The positive cubes that are roots or branching points form
the family
\[
\T^{\mathrm{br}}:=\{Q\in\T^+:Q\in\T^0\text{ or }c(Q)\ge2\}.
\]
For $\mathcal F\subseteq\T$, its boundary $\partial\mathcal F$ consists
of the cubes in $\T\setminus\mathcal F$ with parent in $\mathcal F$.

Set
\begin{equation}
J_n^*:=\max_{Q\in\T_n}\J(Q),\qquad
\dim_\infty(\J):=\liminf_{n\to\infty}\frac{-\log_2J_n^*}{n},
\label{eq:dim-infty}
\end{equation}
with $\max\varnothing=0$ and $-\log_2 0=+\infty$. We assume throughout
that $\J$ is \emph{monotone} under inclusion
($\J(Q')\le\J(Q)$ whenever $Q',Q\in\T$ and $Q'\subseteq Q$),
\emph{uniformly vanishing} ($J_n^*\to0$), and \emph{locally non-vanishing}
in the sense that
\[
c_{\T^+}(Q)\ge1\qquad(Q\in\T^+).
\]
Uniform vanishing ensures that $j_0:=\max_{\T}\J>0$ is attained.

For $x>x_*:=1/j_0$, the \emph{active cubes} form the superlevel set
$\mathcal R_x$ and the \emph{stopped cubes} form its boundary. Thus
\begin{equation}
\mathcal R_x:=\{Q\in\T:\J(Q)\ge x^{-1}\},\qquad
\mathcal H_x:=\partial\mathcal R_x,\qquad H_\J(x):=\#\mathcal H_x.
\label{eq:Gx}
\end{equation}
Equivalently, $Q$ is stopped if it has a parent in $\T$ and
$\J(Q)<x^{-1}\le\J(\widehat Q)$.
On the full tree $\mathcal H_x$ partitions $\Q$.
This is the setting of \cite[\S1.1]{KNadaptive}, with the same standing
assumptions on an arbitrary subfamily $\T\subseteq\D$; there
$\mathcal H_x$ is the minimal $x$-good partition $G_x$, $H$ is denoted
by $M$, and $\T=\D$ is called the classical case. The forest structure
of $\T$ is used here to describe the stopping count through roots and
branching points. Following
\cite{KNspectral,KNhigher,KNadaptive}, we define the \emph{lower and upper
partition entropies} of $\J$ on $\T$ by
\[
\uh_\J:=\liminf_{x\to\infty}\frac{\log H_\J(x)}{\log x},\qquad
\oh_\J:=\limsup_{x\to\infty}\frac{\log H_\J(x)}{\log x}.
\]
If $\uh_\J=\oh_\J$, we denote their common value by $h_\J$ and call it
the \emph{partition entropy} of $\J$ on $\T$. We write $H$ for $H_\J$
when $\J$ is fixed. For a subforest $\mathcal A$ on which the standing
assumptions hold, the corresponding quantities are
$H_{\J|_{\mathcal A}}$, $\uh_{\J|_{\mathcal A}}$ and $\oh_{\J|_{\mathcal A}}$.

\subsection{Main results}

For $x>x_*$, the \emph{superlevel count} in generation $n$ and the
\emph{maximal superlevel count} are given, respectively, by
\begin{equation}
N_n(x):=\#(\T_n\cap\mathcal R_x),\qquad
N^*(x):=\max_{n\ge0}N_n(x).
\label{eq:intro-packing}
\end{equation}
If $\dim_\infty(\J)>0$, then
$N^*(x)\le H(x)\ll(1+\log x)N^*(x)$ as $x\to\infty$.
Thus the lower and upper logarithmic orders of $N^*$ equal
$\uh_\J$ and $\oh_\J$, respectively (Theorem~\ref{thm:diagonal-formalism}).
At each threshold a generation attaining the maximum supplies $N^*(x)$
disjoint cubes of the same side length. This characterization underlies
the applications in the companion paper \cite{KNcompanion}. There we
use these cubes to construct disjointly supported test functions for
estimates of Kreĭn--Feller eigenvalue counts and Sobolev widths, and to
bound quantization errors of positive and negative order.

Under the hypothesis $\dim_\infty(\J)>0$, the partition entropy
$h_\J$ exists precisely when the lower order of $N^*$ equals the critical exponent of the upper
partition function (Corollary~\ref{cor:entropy-existence}).
Examples~\ref{ex:collapse} and~\ref{ex:lacunary} separate these quantities
from the earlier fixed-slope lower bound \eqref{eq:old-lowerF} and from the
critical exponents by generation. Example~\ref{ex:inhom-bern} shows that
the entropy may exist when the partition-function regularity condition
of \cite[Definition~1.10 and Theorem~1.12]{KNadaptive} fails.

On a forest, the stopping count is a sum of nonnegative integer weights
over the active cubes (Lemma~\ref{lem:counting}). The weights are positive
exactly at positive roots and branching points. The unweighted
rearrangement of the values at these cubes determines both entropies,
without a dimension hypothesis (Theorem~\ref{thm:rearrangement}).
Proposition~\ref{prop:gamma-exact} gives the optimal adaptive errors
$\gamma_n$ term by term on the full tree and extends the formula to a
residual error on forests. In particular, if the partition entropy
exists and equals $h\in(0,\infty)$, then $\gamma_n=n^{-1/h+o(1)}$.

The direct and reciprocal stopping zeta functions are the Mellin
transforms of $H$ and $1/H$, respectively. Their convergence thresholds
are $\oh_\J$ and $\uh_\J$, respectively. For the direct transform this is
the classical counting-function formula
\cite{BesicovitchTaylor,LapidusFrankenhuijsen}. Its weighted Dirichlet
series \eqref{eq:zeta-identity} is the geometric zeta function of a
discrete generalized fractal string. Related constructions encode tube
volumes \cite{LapidusRadunovicZubrinic,OlsenTubes} and multifractal
partitions \cite{LapidusRock,LapidusLevyVehelRock,EllisLapidusMackenzieRock}.
The residual-error sequence also gives explicit series for both stopping
transforms (Proposition~\ref{cor:gamma-moments}).

For $h>0$, let $\Xi_\varepsilon$ be the normalized product
\eqref{eq:Xi} of the transforms at $h+\varepsilon$ and $h-\varepsilon$.
Theorem~\ref{prop:reciprocal-tauberian} proves
\[
\Xi_\varepsilon=1+O(\varepsilon)\quad(\varepsilon\downarrow0)
\quad\Longleftrightarrow\quad
\int_{x_*}^{\infty}\frac{(H(x)-Cx^h)^2}{x^{h+1}H(x)}\d x<\infty
\quad\text{for some }C>0.
\]
Either condition implies $H(x)\sim Cx^h$. The multiplicative and smooth-density
models in Section~\ref{sec:models} illustrate exact asymptotics and
persistent logarithmic oscillations.

We use $\N=\{1,2,\ldots\}$, $\N_0=\N\cup\{0\}$, natural logarithms,
$\1_E$ for the indicator of $E$, $\#E$ for its cardinality, and
$t_+=\max\{t,0\}$. For nonnegative functions, $f\ll g$ means
$f\le Cg$ uniformly in the asymptotic variables, $f\asymp g$ means
$f\ll g\ll f$, and $f\sim g$ means $f/g\to1$. All logarithmic orders are understood in the extended real sense.

\section{Stopping counts and superlevel counts}\label{sec:setting}

Every active cube has a stopped descendant: follow an infinite positive
chain, supplied by local non-vanishing, until its first cube with value below
$x^{-1}$. Uniform vanishing ensures this occurs, and the preceding cube
is active.

\begin{proposition}[Basic properties]\label{prop:monotone}
For every $x>x_*$, the family $\mathcal H_x$ is finite, nonempty and
pairwise disjoint; if $\T=\D$, it partitions $\Q$. The function $H$
is nondecreasing, so $0\le\uh_{\J}\le\oh_{\J}\le\infty$.
Both entropies are unchanged on restricting $x$ to
$(\beta^n)_{n\in\N}$ for any $\beta>1$.
\end{proposition}
\begin{proof}
Uniform vanishing makes $\mathcal R_x$, hence $\mathcal H_x$, finite.
A cube attaining $j_0$ has a stopped descendant, proving nonemptiness. If
$Q,Q'\in\mathcal H_x$ and $Q'\subsetneq Q$, then
\[
x^{-1}\le\J(\widehat{Q'})\le\J(Q)<x^{-1},
\]
a contradiction. Dyadic nesting therefore gives disjointness.

If $\T=\D$, then $\J(\Q)=j_0$, and each point lies in the first
cube below threshold along its dyadic path, proving the partition property.

For $y>x$, each $Q\in\mathcal H_x$ either remains stopped, if
$\J(Q)<y^{-1}$, or belongs to $\mathcal R_y$ and has a stopped
descendant in $\mathcal H_y$. Disjointness gives an injection
$\mathcal H_x\to\mathcal H_y$, hence $H(x)\le H(y)$.
The final assertion follows from
$H(\beta^n)\le H(x)\le H(\beta^{n+1})$ when
$\beta^n\le x<\beta^{n+1}$.
\end{proof}

\subsection{Stopping weights and branching}\label{sec:weights}

For $Q\in\T^+$ define the \emph{stopping weight}
\[
w(Q):=c(Q)-1+\1_{\T^0}(Q).
\]
For $Q\in\T^+$, local non-vanishing gives
$1\le c_{\T^+}(Q)\le c(Q)\le2^d$. Thus $0\le w(Q)\le2^d$, and
$w(Q)>0$ precisely when $Q\in\T^{\mathrm{br}}$. The count $c(Q)$ in
the stopping weight includes zero-valued children.

\begin{lemma}[Counting identity]\label{lem:counting}
For every $x>x_*$,
\begin{equation}
H(x)=\sum_{Q\in\mathcal R_x}w(Q)
=\sum_{Q\in\mathcal R_x}\bigl(c(Q)-1+\1_{\T^0}(Q)\bigr).
\label{eq:mainEquality}
\end{equation}
In particular,
\begin{equation}
H(x)\le2^d\,\#\mathcal R_x.
\label{eq:H-upper}
\end{equation}
\end{lemma}
\begin{proof}
Monotonicity makes parents in $\T$ of active cubes active; hence
$\mathcal R_x$ has root set $\T^0\cap\mathcal R_x$.
Its children in $\T$ form the disjoint union
$(\mathcal R_x\setminus\T^0)\cup\mathcal H_x$, each with a unique parent. Thus
\[
\sum_{Q\in\mathcal R_x}c(Q)
=\#(\mathcal R_x\setminus\T^0)+H(x).
\]
Rearranging gives \eqref{eq:mainEquality}; $w\le2^d$ gives \eqref{eq:H-upper}.
\end{proof}

\begin{remark}[Roots]\label{rem:roots}
The contribution $\#(\T^0\cap\mathcal R_x)$ equals one for all
$x>x_*$ exactly when $\T$ has one positive root, equivalently when
$\T^+$ is a rooted tree. Indeed, monotonicity keeps paths to roots
positive, so a unique positive root attains $j_0$, while any two are
eventually active. This root may be any dyadic cube; closure under dyadic
parents forces it to be $\Q$. With finitely many positive roots, their
contribution eventually equals their number.
\end{remark}

\begin{proposition}[Roots and branching points]\label{prop:branching-family}
For every $x>x_*$,
\begin{equation}
\#(\T^{\mathrm{br}}\cap\mathcal R_x)
\le H(x)\le2^d\,\#(\T^{\mathrm{br}}\cap\mathcal R_x).
\label{eq:branch-sandwich}
\end{equation}
Thus $H(x)\asymp\#\mathcal R_x$ uniformly for $x>x_*$ exactly when
the proportion of active cubes in $\T^{\mathrm{br}}$ is bounded away
from zero. In particular:
\begin{enumerate}[label=\textup{(\roman*)}]
\item If
\begin{equation}
c(Q)\ge2\qquad(Q\in\T^+),
\label{eq:branching-condition}
\end{equation}
then, for every $x>x_*$,
\begin{equation}
\#\mathcal R_x\le H(x)\le2^d\,\#\mathcal R_x.
\label{eq:branching-comparison}
\end{equation}
If $\T$ contains all dyadic children of its cubes, then
\begin{equation}
H(x)=\#(\T^0\cap\mathcal R_x)+(2^d-1)\#\mathcal R_x,
\qquad
(2^d-1)\#\mathcal R_x\le H(x)\le2^d\,\#\mathcal R_x.
\label{eq:forest-count}
\end{equation}
\item If, for some $k\in\N_0$, every chain of zero-weight cubes
in $\T^+$ has at most $k$ members, then, for every $x>x_*$,
\begin{equation}
\#\mathcal R_x\le(2k+1)H(x).
\label{eq:chain-comparison}
\end{equation}
For $k=0$, this means $w\ge1$ on $\T^+$, as implied by
\eqref{eq:branching-condition}.
\end{enumerate}
No positive $L^\infty$-dimension is required.
\end{proposition}
\begin{proof}
The weights in \eqref{eq:mainEquality} lie in $[1,2^d]$ on
$\T^{\mathrm{br}}$ and vanish elsewhere, proving
\eqref{eq:branch-sandwich} and the stated equivalence.

(i) Condition~\eqref{eq:branching-condition} gives $w\ge1$, hence
\eqref{eq:branching-comparison}. With all children present, $c=2^d$
gives \eqref{eq:forest-count} by \eqref{eq:mainEquality}. On $\D$ this
is the classical outer-leaf count
$H(x)=1+(2^d-1)\#\mathcal R_x$ \cite[Section~2.1]{BinevEtAl05}.

(ii) From each zero-weight active cube, follow its unique child, which
is positive by local non-vanishing. Within $k$ steps one reaches an
active cube of positive weight or a stopped cube. Each endpoint has
at most $k$ starting cubes among its nearest ancestors. By
\eqref{eq:branch-sandwich}, at most $H(x)$ endpoints are active;
at most $H(x)$ are stopped. Thus at most $2kH(x)$
active cubes have zero weight and at most $H(x)$ have positive weight,
proving \eqref{eq:chain-comparison}.
\end{proof}

A planar dyadic tree with exactly three children at each cube satisfies
\eqref{eq:branching-condition}. For the stopping counts of two measures
on such a tree, see \cite[Example~4.5]{KNcompanion}. The \emph{Dirichlet family}
\[
\mathcal S_D:=\{Q\in\D:\overline Q\cap\partial\Q=\varnothing\}
\]
contains all children, so \eqref{eq:forest-count} applies under the
standing assumptions. Any nonzero restriction from $\D$ to
$\mathcal S_D$ preserves these assumptions. Active roots need not be
unique: for $d=1$, $\J(Q)=\ell(Q)$ and $4<x<8$, the two active
interior intervals are roots and their four children are stopped,
giving $\#\mathcal R_x=2$ and $H(x)=4$.

\subsection{Superlevel counts}\label{sec:lower-mf}

With $N_n(x)$ and $N^*(x)$ as in \eqref{eq:intro-packing}, let
\[
L(x):=\#\{n\ge0:N_n(x)>0\}
\]
be the number of generations meeting $\mathcal R_x$.

\begin{lemma}[Comparison with single-generation counts]\label{lem:level-reduction}
For every $x>x_*$,
\begin{equation}
\frac{H(x)}{2^d}\le\#\mathcal R_x
\le L(x)N^*(x)\le L(x)H(x).
\label{eq:packing-comparison}
\end{equation}
If $0<\vartheta<\dim_\infty(\J)$, then there is $n_0\in\N$ such that
\begin{equation}
L(x)\le n_0+\vartheta^{-1}(\log_2x)_+\qquad(x>x_*).
\label{eq:occupied-levels}
\end{equation}
\end{lemma}
\begin{proof}
The first inequality is \eqref{eq:H-upper}. Active cubes of one
generation are disjoint, hence have distinct stopped descendants;
thus $N_n(x)\le H(x)$. Also,
$\#\mathcal R_x=\sum_{n\ge0}N_n(x)\le L(x)N^*(x)$.

Choose $n_0\in\N$ with $J_n^*\le2^{-\vartheta n}$ for $n\ge n_0$.
At these generations, $N_n(x)>0$ implies
$x^{-1}\le J_n^*\le2^{-\vartheta n}$, hence $n\le\vartheta^{-1}\log_2x$,
giving \eqref{eq:occupied-levels}.
\end{proof}

No closure under parents or children is needed for the depth bound.

\begin{remark}\label{rem:dim-bound}
Since $N_n(x)\le2^{dn}$, the depth bound gives
$N^*(x)\ll x^{d/\vartheta}$ for $0<\vartheta<\dim_\infty(\J)$, hence
$\oh_\J\le d/\vartheta$ by \eqref{eq:packing-comparison}.
Letting $\vartheta\uparrow\dim_\infty(\J)$ yields
\[
\oh_\J\le\frac{d}{\dim_\infty(\J)}<\infty
\qquad\text{if }\dim_\infty(\J)>0,
\]
with $d/\infty:=0$.
\end{remark}

\begin{theorem}[Superlevel characterization of the partition entropies]
\label{thm:diagonal-formalism}
If $\dim_\infty(\J)>0$, then
\begin{equation}
\uh_\J=\liminf_{x\to\infty}\frac{\log N^*(x)}{\log x},
\qquad
\oh_\J=\limsup_{x\to\infty}\frac{\log N^*(x)}{\log x}.
\label{eq:diagonal-h}
\end{equation}
\end{theorem}
\begin{proof}
By \eqref{eq:packing-comparison} and \eqref{eq:occupied-levels},
\[
0\le\frac{\log H(x)-\log N^*(x)}{\log x}
\le\frac{\log(2^dL(x))}{\log x}
=O\!\left(\frac{\log\log x}{\log x}\right)
\qquad(x\to\infty).
\]
Both identities follow.
\end{proof}

\subsection{Partition functions and existence of the entropy}

For comparison with \cite{KNadaptive}, set
\begin{equation}
\uF_\J:=\sup_{\alpha>0}\liminf_{n\to\infty}
\frac{\bigl(\log_2N_n(2^{\alpha n})\bigr)_+}{\alpha n}.
\label{eq:old-lowerF}
\end{equation}
The bound $N_n(2^{\alpha n})\le H(2^{\alpha n})$ for large $n$
and Proposition~\ref{prop:monotone} give $\uF_\J\le\uh_\J$.
Here, unlike \eqref{eq:diagonal-h}, the threshold is tied to the
generation before the lower limit is taken.

For $n\in\N$ and $q\ge0$, define the partition functions and critical exponents
\[
\begin{aligned}
\tau_{\J,n}(q)&:=\frac1n\log_2\sum_{Q\in\T_n}\J(Q)^q,
&\tau_\J(q)&:=\limsup_{n\to\infty}\tau_{\J,n}(q),\\
q_n&:=\inf\{q\ge0:\tau_{\J,n}(q)<0\},
&\mathfrak q_\J&:=\inf\{q\ge0:\tau_\J(q)<0\},
\end{aligned}
\]
with $0^0:=0$ and $\inf\varnothing:=\infty$.
Local non-vanishing supplies a positive cube in each sufficiently large
generation. Once $0<J_n^*<1$, $\tau_{\J,n}$ has a unique zero $q_n\ge0$.
Under the additional assumption that $\tau_{\J,n}(a)$ is eventually
bounded below for some $a>0$, the following identity is given in
\cite[\S1.4 and Theorem~1.4]{KNadaptive}. We prove it here without
that assumption, allowing $\dim_\infty(\J)=\infty$:
\begin{equation}
\dim_\infty(\J)>0
\quad\Longrightarrow\quad
\mathfrak q_\J=\limsup_{n\to\infty}q_n=\oh_\J.
\label{eq:critical-limsup}
\end{equation}
\begin{proof}[Proof of \eqref{eq:critical-limsup}]
Fix $0<\vartheta<\dim_\infty(\J)$ and set
$A_n(q):=\sum_{Q\in\T_n}\J(Q)^q$, $n\ge0$.
Eventually $0<J_n^*\le2^{-\vartheta n}<1$, $A_n(q_n)=1$ and $q_n\le d/\vartheta$.
For $\delta>0$,
\[
A_n(q_n+\delta)\le2^{-\vartheta n\delta},
\qquad
A_n(q_n-\delta)\ge2^{\vartheta n\delta}
\quad\text{when }q_n\ge\delta.
\]
Thus $\tau_\J(q)<0$ for $q>\limsup_nq_n$ and
$\tau_\J(q)>0$ for $0\le q<\limsup_nq_n$, proving
$\mathfrak q_\J=\limsup_nq_n$.

For $q>\mathfrak q_\J$, the first bound gives
$\sum_{n\ge0}A_n(q)<\infty$ and
\[
H(x)\le2^d\#\mathcal R_x
\le2^dx^q\sum_{n\ge0}A_n(q),
\]
so $\oh_\J\le\mathfrak q_\J$. Conversely, for $q>p>\oh_\J$
and small $t>0$, $N_n(1/t)\le H(1/t)\le Ct^{-p}$ uniformly in $n$.
Writing $\J(Q)^q=q\int_0^{\J(Q)}t^{q-1}\d t$ and summing over
$Q\in\T_n$ gives, for large $n$,
\[
A_n(q)=q\int_0^{J_n^*}t^{q-1}N_n(1/t)\d t
\le\frac{Cq}{q-p}(J_n^*)^{q-p}
\le\frac{Cq}{q-p}\,2^{-\vartheta n(q-p)}.
\]
Thus $\tau_\J(q)<0$ and $\mathfrak q_\J\le q$;
let $q\downarrow\oh_\J$.
\end{proof}
The sequence $(q_n)$ may converge without the partition entropy existing,
and its limit does not determine the lower entropy (Example~\ref{ex:lacunary}).

\begin{corollary}[Existence of the partition entropy]
\label{cor:entropy-existence}
Assume $\dim_\infty(\J)>0$. The partition entropy exists if and only if
\[
\liminf_{x\to\infty}\frac{\log N^*(x)}{\log x}=\mathfrak q_\J.
\]
Then $h_\J=\mathfrak q_\J$. In particular, the partition entropy exists if
$\mathfrak q_\J=0$.
\end{corollary}
\begin{proof}
Combine Theorem~\ref{thm:diagonal-formalism} with
$0\le\uh_\J\le\oh_\J=\mathfrak q_\J$ from \eqref{eq:critical-limsup}.
\end{proof}

\begin{remark}\label{rem:tree-extension}
In Theorem~\ref{thm:diagonal-formalism}, the weaker condition
$\log L(x)=o(\log x)$ as $x\to\infty$ suffices in place of
$\dim_\infty(\J)>0$, by the same proof.
\end{remark}

\subsection{Examples of entropy and critical exponents}\label{sec:entropy-examples}

The following examples separate the upper partition function, critical
exponents by generation and partition entropies. Throughout this subsection,
$T:=\log_2x$ and $\T=\D$.

\begin{example}[Oscillating level increments]
\label{ex:levels} Let $S_{0}:=0$ and $S_{n}:=\sum^{n}_{j=1}c_{j}$
with $0<c_{-}\le c_{j}\le c_{+}<\infty$, and let $\J(Q):=2^{-S_{n}}$
for $Q\in\D_{n}$. Then $\dim_{\infty}(\J)\ge c_{-}>0$. For $S_{n}\le T<S_{n+1}$
we have $\mathcal{H}_{x}=\D_{n+1}$ and $H(x)=2^{d(n+1)}$. Since
$S_{n+1}/S_{n}\to1$, 
\begin{equation}
\uh_{\J}=\frac{d}{\limsup_{n\to\infty}S_{n}/n},\qquad\oh_{\J}=\frac{d}{\liminf_{n\to\infty}S_{n}/n}.\label{eq:levelindices}
\end{equation}
Also, $\tau_{\J,n}(q)=d-qS_n/n$ and $q_n=dn/S_n$.
Any $0<u<v<\infty$ is realized by alternating $c_j=d/v$ and $d/u$
on blocks of lengths $\ell_k$ with $\ell_k/(\ell_1+\cdots+\ell_{k-1})\to\infty$:
then $\uh_\J=u$ and $\oh_\J=v$. 
\end{example}

\begin{example}[Sparse nested subfamilies]
\label{ex:collapse} Let $d=1$ and $a>0$. Choose integers $2\le n_{1}<n_{2}<\cdots$
with $n_{1}\ge a$ and $n_{k-1}/n_{k}\to0$, and nested intervals
$\Lambda_{k}\in\D_{n_{k}}$. For $m\ge0$ let 
\[
\mathcal{L}_{m}:=\begin{cases}
\D_{m}, & m<n_{1},\\
\{Q\in\D_{m}:Q\subseteq\Lambda_{k}\}, & n_{k}\le m<n_{k+1},
\end{cases}
\]
and 
\[
\J(Q):=2^{-am}\quad(Q\in\mathcal{L}_{m}),\qquad\J(Q):=2^{-m^{2}}\quad(Q\in\D_{m}\setminus\mathcal{L}_{m}).
\]
An interval outside $\mathcal L_{m-1}$ has no child in $\mathcal L_m$;
children leave these families only at $m=n_k$, where $m^2\ge am$.
Thus $\J$ is positive, monotone and uniformly vanishing, with
$\dim_\infty(\J)=a$.

For $n_{k}\le m<n_{k+1}$, 
\[
\#\mathcal{L}_{m}=2^{m-n_{k}},\qquad\sum_{Q\in\D_{m}}\J(Q)^{q}=2^{m-n_{k}-amq}+(2^{m}-2^{m-n_{k}})2^{-qm^{2}}.
\]
At $m=n_k$ the sum tends to zero for every $q>0$, giving
$q_{n_k}\to0$ and $\liminf_{n\to\infty}q_n=0$.
Also, $\limsup_m\tau_{\J,m}(q)\le1-aq$, with equality as a limit
along $m=n_{k+1}-1$; thus $\tau_\J(q)=1-aq$ for $q\ge0$.
Finally, $N_{n_k}(2^{\alpha n_k})\le1$ eventually for every $\alpha>0$,
so $\uF_\J=0$.

For $m:=\lfloor T/a\rfloor$ and $n_k\le m<n_{k+1}$, eventually
\[
\max_{0\le j\le m}\#\mathcal{L}_{j}=2^{e_{m}},\qquad e_{m}:=\max\{n_{k}-1-n_{k-1},\,m-n_{k}\},
\]
with the maximum at $j=n_k-1$ or $j=m$, since $n_{k-1}/n_k\to0$.
Active intervals outside the $\mathcal L_j$ have generation at most
$\sqrt T$ and number at most $2^{\sqrt T+1}$. As $e_m\ge m/3$
eventually, \eqref{eq:forest-count} gives
\[
\log_{2}H(x)=\max\{n_{k}-n_{k-1},\,m-n_{k}\}+O(\log T).
\]
After division by $T=am+O(1)$, the lower and upper limits occur
along $m=2n_k-n_{k-1}$ and $m=n_{k+1}-1$, respectively. Hence
\[
\uF_{\J}=\liminf_{n\to\infty}q_n=0<\uh_{\J}=\frac{1}{2a}<\oh_{\J}=\frac{1}{a}.
\]
By Example~\ref{ex:levels}, $\J(Q)=2^{-am}$ on $\D_m$ has the same
upper partition function but entropy $1/a$. Thus the upper partition
function does not determine the lower entropy. 
\end{example}

\begin{example}[Lacunary scales]
\label{ex:lacunary} Let $d=1$, $q_{0}>0$, and let $r\ge2$ be
an integer. Let $\Lambda_{n}$ be the leftmost interval of $\D_{n}$
and, for $n\ge1$, $\Lambda'_{n}$ its sibling. Put 
\[
n_{k}:=r^{k}\quad(k\ge0),\qquad t_{k}:=\frac{(r-1)n_{k-1}}{q_{0}},\qquad m_{k}:=2^{n_{k}-n_{k-1}}=2^{q_{0}t_{k}}\quad(k\ge1).
\]
Let $\mathcal{C}_{k}$ consist of all dyadic subintervals of $\Lambda'_{n_{k-1}}$
of generation at most $n_k$ and, for each of the $m_k$ subintervals
of generation $n_k$, its leftmost descendant at each generation
$n_k+1,\ldots,n_{k+1}$. Thus 
\[
\#(\mathcal{C}_{k}\cap\D_{n})=\begin{cases}
2^{n-n_{k-1}}, & n_{k-1}\le n\le n_{k},\\
m_{k}, & n_{k}<n\le n_{k+1},\\
0, & \text{otherwise}.
\end{cases}
\]
These families are disjoint and contain no $\Lambda_n$. Set
$\mathcal I_n:=\D_n\setminus(\{\Lambda_n\}\cup\bigcup_{k\ge1}\mathcal C_k)$ and
\[
\J(\Lambda_{n}):=2^{-(r-1)n/q_{0}},\quad\J(Q):=2^{-t_{k}}\ \ (Q\in\mathcal{C}_{k}),\quad\J(Q):=2^{-rn/q_{0}}\ \ (Q\in\mathcal{I}_{n}).
\]
These positive values do not increase from parent to child.
For $n_k<n\le n_{k+1}$, $J_n^*=2^{-t_k}$, so
\[
\vartheta:=\dim_{\infty}(\J)=\frac{r-1}{q_{0}r^{2}}>0.
\]

At these generations, $\mathcal C_k$ contributes $m_k2^{-q_0t_k}=1$
to the $q_0$-sum, $\mathcal C_{k+1}$ at most $1$, and the remaining
intervals at most $3$. Thus
\[
1\le\sum_{Q\in\D_{n}}\J(Q)^{q_{0}}\le5,\qquad q_{0}\le q_{n}\le q_{0}+\frac{\log_{2}5}{\vartheta n},
\]
hence $q_n\to q_0$ and $\mathfrak q_\J=\oh_\J=q_0$
by \eqref{eq:critical-limsup}.

For $t_k\le T<t_{k+1}$, precisely $\mathcal C_i$ with $i\le k$
are active. Their union has size at most $CTm_k$, since
$\sum_{i\le k}m_i\le2m_k$ and $n_{k+1}=O(t_k)$.
The remaining active intervals comprise $O(T)$ of the $\Lambda_n$
and at most $2^{q_0T/r+1}\le2m_k$ of the $\mathcal I_n$.
Thus \eqref{eq:forest-count} gives
\[
\log_{2}H(x)=q_{0}t_{k}+O(\log T)\qquad(t_{k}\le T<t_{k+1}).
\]
Since $t_{k+1}=rt_{k}$, we obtain $\uh_{\J}=q_{0}/r$ and $\oh_{\J}=q_{0}$.
For $\alpha:=(r-1)/(q_{0}r)$ and $n_{k}<n\le n_{k+1}$ we have $t_{k}\le\alpha n$,
whence $N_{n}(2^{\alpha n})\ge m_{k}$ and 
\[
\frac{\log_{2}N_{n}(2^{\alpha n})}{\alpha n}\ge\frac{q_{0}n_{k}}{n}\ge\frac{q_{0}}{r}.
\]
Together with $\uF_{\J}\le\uh_{\J}$ this gives 
\[
\uF_{\J}=\uh_{\J}=\frac{q_{0}}{r}<\oh_{\J}=\liminf_{n\to\infty}q_n=\mathfrak{q}_{\J}=q_{0}.
\]
Thus $q_n\to q_0$ does not imply entropy existence. Together with
Example~\ref{ex:collapse}, this also rules out either general ordering
of $\uh_\J$ and $\liminf_{n\to\infty}q_n$. 
\end{example}

\begin{example}[Inhomogeneous Bernoulli products]
\label{ex:inhom-bern} For $d=1$ and $p\in(0,1/2)$, alternate
$(p_{j,0},p_{j,1})=(1/2,1/2)$ and $(p,1-p)$ on blocks as in
Example~\ref{ex:levels}; for such inhomogeneous Bernoulli products
see \cite{BatakisTestud}. For $\omega\in\{0,1\}^n$,
let $Q_\omega\in\D_n$ have left endpoint $\sum_{j=1}^n\omega_j2^{-j}$ and define
the probability measure $\mu$ and set function $\J_t$ by
\[
\mu(Q_{\omega})=\prod^{n}_{j=1}p_{j,\omega_{j}},\qquad\J_{t}(Q):=\mu(Q)^{t}\quad(t>0).
\]
We have $\dim_\infty(\J_t)\ge-t\log_2(1-p)>0$. Summing
$px^{-1/t}\le\mu(Q)<x^{-1/t}$ over $Q\in\mathcal H_x$ gives
\begin{equation}
x^{1/t}<H_{\J_t}(x)\le p^{-1}x^{1/t},\qquad h_{\J_t}=1/t.\label{eq:JtEntropy}
\end{equation}
See also \cite[Corollary~1.6]{KNadaptive}. If $\theta_n$ is the
proportion of levels with $(p_{j,0},p_{j,1})=(1/2,1/2)$ among the first $n$, then
\begin{equation}
\tau_{\J_{t},n}(q)=\theta_{n}(1-tq)+(1-\theta_{n})\log_{2}\bigl(p^{tq}+(1-p)^{tq}\bigr).\label{eq:inhompressure}
\end{equation}
Since $\theta_n$ accumulates at $0$ and $1$,
\[
\tau_{\J_t}(q)=\max\bigl\{1-tq,\ \log_2\bigl(p^{tq}+(1-p)^{tq}\bigr)\bigr\},
\]
which has distinct one-sided derivatives $-t$ and
$t(p\log_2p+(1-p)\log_2(1-p))>-t$ at $q=1/t$.
Neither alternative for partition-function regularity in
\cite{KNadaptive} holds. 
\end{example}

\section{Stopping zeta functions}\label{sec:two-sided}

Fix $\J$. On their domains of absolute convergence, define its
\emph{direct} and \emph{reciprocal stopping zeta functions} by
\begin{align}
\Zp_{\J}(s) & :=s\int^{\infty}_{x_{*}}H(x)x^{-s-1}\d x,\label{eq:pluszeta}\\
\Zm_{\J}(s) & :=\int^{\infty}_{x_{*}}\frac{x^{s-1}}{H(x)}\d x.\label{eq:minuszeta}
\end{align}
We abbreviate these to $\Zp$ and $\Zm$.

\subsection{Abscissae of convergence}

\begin{theorem}[Abscissae of convergence] \label{thm:abscissa} The
functions $\Zp$ and $\Zm$ are holomorphic in the half-planes $\{\Re s>\oh_{\J}\}$
and $\{\Re s<\uh_{\J}\}$, respectively, and 
\begin{align}
\oh_{\J} & =\inf\left\{ \sigma>0:\Zp(\sigma)<\infty\right\} ,\label{eq:upperabscissa}\\
\uh_{\J} & =\sup\left\{ \sigma\in\R:\Zm(\sigma)<\infty\right\} .\label{eq:lowerabscissa}
\end{align}
In particular, the partition entropy exists if and only if the two
abscissae coincide. \end{theorem}
\begin{proof}
Monotonicity on $[2^n,2^{n+1}]$ reduces convergence to that of
$\sum_n2^{-n\sigma}H(2^n)$ for the direct integral ($\sigma>0$), and
$\sum_n2^{n\sigma}/H(2^n)$ for the reciprocal integral ($\sigma\in\R$).
The root test and Proposition~\ref{prop:monotone} give the two
abscissae; local uniform domination gives holomorphy.
\end{proof}

This also applies to positive, nondecreasing, locally bounded $H$.
At a domain endpoint, rather than an interior lower limit, one needs
local integrability of $1/H$; for stopping counts, $H\ge1$ ensures this.

\subsection{Series representations}\label{sec:edge}

For real $s>0$ we interpret $\Zp(s)\in[0,\infty]$ by its nonnegative
defining integral. Since $\J\le j_0=x_*^{-1}$, Tonelli's theorem gives,
for every $u:\T^+\to[0,\infty)$,
\begin{equation}
s\int_{x_*}^{\infty}\Bigl(\sum_{Q\in\mathcal R_x}u(Q)\Bigr)x^{-s-1}\d x
=\sum_{Q\in\T^+}u(Q)\,\J(Q)^s
\qquad(s>0).
\label{eq:count-mellin}
\end{equation}

\begin{proposition}[Dirichlet series representation]\label{prop:fulltree-zeta}
For $s>0$, the direct stopping zeta function satisfies
\begin{equation}
\Zp(s)=\sum_{Q\in\T^{\mathrm{br}}}w(Q)\,\J(Q)^s
\label{eq:zeta-identity}
\end{equation}
in $[0,\infty]$. The series converges absolutely and represents $\Zp(s)$
for complex $s$ with $\Re s>\oh_\J$. On the full tree,
$w(\Q)=2^d$ and $w(Q)=2^d-1$ for $Q\in\T^+\setminus\{\Q\}$, so that
\begin{align}
H(x)&=1+(2^d-1)\,\#\mathcal R_x\qquad(x>x_*),\label{eq:M-N}\\
\Zp(s)&=\J(\Q)^s+(2^d-1)\sum_{Q\in\T^+}\J(Q)^s\qquad(s>0).\label{eq:fullzeta}
\end{align}
\end{proposition}
\begin{proof}
For $s>0$, apply \eqref{eq:count-mellin} with $u=w$ and
Lemma~\ref{lem:counting}; only $Q\in\T^{\mathrm{br}}$ contribute.
For $\Re s>\oh_\J$, the series at $\Re s$ is finite by
Theorem~\ref{thm:abscissa}, so absolute convergence justifies the same
calculation. On $\D$, \eqref{eq:mainEquality} and \eqref{eq:zeta-identity}
become \eqref{eq:M-N} and \eqref{eq:fullzeta}.
\end{proof}

\begin{remark}[Unweighted sums]\label{rem:unweighted}
Since $1\le w(Q)\le2^d$ on $\T^{\mathrm{br}}$,
\begin{equation}
\sum_{Q\in\T^{\mathrm{br}}}\J(Q)^s
\le\Zp(s)\le2^d\sum_{Q\in\T^{\mathrm{br}}}\J(Q)^s
\le2^d\sum_{Q\in\T^+}\J(Q)^s \qquad(s>0).
\label{eq:zeta-branch}
\end{equation}
Thus $\oh_\J$ is the infimum of the $s>0$ for which the sum over
$\T^{\mathrm{br}}$ converges; this infimum is zero for a finite family.
For the sum over all of $\T^+$ the infimum is at least $\oh_\J$.
Under the bounded-chain condition of
Proposition~\ref{prop:branching-family}\textup{(ii)} with bound $k$,
\eqref{eq:chain-comparison} and \eqref{eq:count-mellin} give
$\sum_{Q\in\T^+}\J(Q)^s\le(2k+1)\Zp(s)$, so the two infima coincide.
This includes families closed under taking children, such as
$\mathcal S_D$, regardless of $\dim_\infty(\J)$.
\end{remark}

\subsection{Rearrangements and generalised adaptive approximation}\label{sec:adaptive}

\begin{theorem}[Rearrangement formula]\label{thm:rearrangement}
Let $a_1\ge a_2\ge\cdots$ be the nonincreasing rearrangement of
$(\J(Q))_{Q\in\T^{\mathrm{br}}}$, taking one term per cube and appending
zeros if the family is finite. Then
\begin{equation}
\uh_\J=\liminf_{n\to\infty}\frac{\log n}{-\log a_n},\qquad
\oh_\J=\limsup_{n\to\infty}\frac{\log n}{-\log a_n},
\label{eq:twoindices-br}
\end{equation}
with $-\log0:=\infty$, and
\begin{equation}
\oh_\J=\inf\Bigl\{s>0:\sum_{n\ge1}a_n^s<\infty\Bigr\}.
\label{eq:twoindices}
\end{equation}
The same formulas hold for the rearrangement of all positive cube values,
one term per cube, if $\log(\#\mathcal R_x/H(x))=o(\log x)$ as $x\to\infty$.
\end{theorem}
\begin{proof}
Following the inversion argument of Kesseböhmer and Zhu
\cite[Lemma~2.2]{KZnumbers}, set $M(x):=\#\{n\ge1:a_n\ge x^{-1}\}$.
For $\T^{\mathrm{br}}$, $M(x)=\#(\T^{\mathrm{br}}\cap\mathcal R_x)$,
so $M\le H\le2^d M$ by \eqref{eq:branch-sandwich}.
For $\T^+$, $M(x)=\#\mathcal R_x$. In either case the hypotheses
give the same logarithmic orders for $M$ and $H$.

For a finite family both orders vanish. Otherwise $a_n\downarrow0$
by uniform vanishing. With $m=M(x)$ and $x$ large,
$a_{m+1}<x^{-1}\le a_m$, so
\[
\frac{\log m}{-\log a_{m+1}}\le\frac{\log M(x)}{\log x}
\le\frac{\log m}{-\log a_m}.
\]
The reverse bounds follow from $M((2a_n)^{-1})<n\le M(a_n^{-1})$
and $\log((2a_n)^{-1})\sim-\log a_n$. This proves \eqref{eq:twoindices-br}.
For \eqref{eq:twoindices}, integrate $M$ by \eqref{eq:count-mellin}
and apply the direct abscissa formula of Theorem~\ref{thm:abscissa}.
\end{proof}

The hypothesis for using all positive cube values follows from the
bounded-chain condition of Proposition~\ref{prop:branching-family}\textup{(ii)}
or from $\log L(x)=o(\log x)$, by \eqref{eq:H-upper},
\eqref{eq:chain-comparison} and \eqref{eq:packing-comparison}.
In particular, it holds if $\dim_\infty(\J)>0$ or if $\T$ is closed
under taking children.

\begin{remark*}[Stopping multiplicities]
By \eqref{eq:mainEquality}, the weighted count is
\begin{equation}
H(x)=\sum_{Q\in\T^{\mathrm{br}}\cap\mathcal R_x}w(Q)
\qquad(x>x_*).
\label{eq:weighted-rearrangement}
\end{equation}
The weighted rearrangement therefore has the same logarithmic orders
by the preceding inversion argument. Proposition~\ref{prop:gamma-exact}
identifies its terms with the optimal residual errors.
On $\D$, every positive cube is a branching point, so \eqref{eq:M-N}
already determines $H$ from the unweighted count.
\end{remark*}

\begin{example}[Chains]\label{ex:chain}
To see what the multiplicities record, retain $m$ children of the root
and a single infinite chain below each, where $1\le m\le2^d$.
Assign the value $(n+1)^{-1}$ at generation $n$. The root is the
only cube in $\T^{\mathrm{br}}$ for every $m$, so the unweighted
sequence is always $(1,0,0,\ldots)$, while $H(x)=m$ for $x>1$.
For $m=1$, write $Q_n$ for the cube at generation $n$. Then
$\mathcal H_x=\{Q_{\lfloor x\rfloor}\}$ and $L(x)=\lfloor x\rfloor$.
On this chain $h_\J=0$, whereas the sequence of all positive values
is $(1/n)_{n\ge1}$ and has both orders one.
For the extension $\widetilde{\J}$ by zero to $\D$, the maximal superlevel
count is still one. Now $H_{\widetilde{\J}}(x)=1+(2^d-1)\lfloor x\rfloor$,
so $h_{\widetilde{\J}}=1$. Thus even on $\D$ the
single-generation formula of Theorem~\ref{thm:diagonal-formalism} can fail
without a depth hypothesis (Remark~\ref{rem:tree-extension}).
\end{example}

The partition problem from the introduction has the following extension
to a forest. Here the budget counts cubes in $\partial\mathcal F$,
which need not cover the unit cube. For finite $\mathcal F\subseteq\T^+$, let
\[E(\mathcal F):=\max_{Q\in\T\setminus\mathcal F}\J(Q)\]
 be its
\emph{residual error}, and set
\begin{equation}
\gamma_n:=\inf\{E(\mathcal F):\mathcal F\subseteq\T^+\text{ finite},
\ \#\partial\mathcal F\le n\},\qquad n\in\N_0 .
\label{eq:gamma-def}
\end{equation}
Every deepest cube of a nonempty $\mathcal F$ has a child in
$\partial\mathcal F$, so $\gamma_0=E(\varnothing)=j_0$.

\begin{proposition}[Optimal residual errors]\label{prop:gamma-exact}
For $x>x_*$,
\begin{equation}
H(x)=\min\{\#\partial\mathcal F:\mathcal F\subseteq\T^+\text{ finite},
\ E(\mathcal F)<x^{-1}\},
\label{eq:H-min}
\end{equation}
with minimizer $\mathcal R_x$. The sequence $(\gamma_n)_{n\ge0}$ is the
nonincreasing rearrangement of the cube values with multiplicities
$w(Q)$, extended by zeros if finite. More precisely,
\begin{equation}
H(x)\le n\quad\Longleftrightarrow\quad\gamma_n<x^{-1}
\qquad(x>x_*,\ n\in\N_0).
\label{eq:threshold-equiv}
\end{equation}
Consequently,
\begin{equation}
\liminf_{n\to\infty}\frac{\log\gamma_n}{\log n}=-\frac1{\uh_\J},\qquad
\limsup_{n\to\infty}\frac{\log\gamma_n}{\log n}=-\frac1{\oh_\J},
\label{eq:gammaexponents}
\end{equation}
with $\log0:=-\infty$, $1/0:=\infty$ and $1/\infty:=0$.
On $\D$, for $n\ge1$, $\gamma_n$ is the minimum of $\max_{Q\in\mathcal P}\J(Q)$
over dyadic partitions $\mathcal P$ of $\Q$ with at most $n$ cubes.
In this full-tree case, the unweighted sequence in
Theorem~\ref{thm:rearrangement} gives
\begin{equation}
\gamma_n=a_{1+\lfloor(n-1)/(2^d-1)\rfloor}\qquad(n\ge1).
\label{eq:gamma-rearr}
\end{equation}
\end{proposition}
\begin{proof}
We have $\partial\mathcal R_x=\mathcal H_x$ and, by uniform vanishing,
$E(\mathcal R_x)<x^{-1}$. Conversely,
$E(\mathcal F)<x^{-1}$ implies $\mathcal R_x\subseteq\mathcal F$.
Each $Q\in\mathcal H_x$ is then either in $\partial\mathcal F$
or in $\mathcal F$. In the latter case follow positive children until
first leaving $\mathcal F$. The resulting boundary cubes are distinct,
since the cubes in $\mathcal H_x$ are disjoint. This proves
\eqref{eq:H-min}, hence \eqref{eq:threshold-equiv}.
By \eqref{eq:weighted-rearrangement}, the $(n+1)$st weighted term is
below $x^{-1}$ exactly when $H(x)\le n$, with trailing zeros as above.
Since all terms and residual errors lie in $[0,j_0]$,
\eqref{eq:threshold-equiv} identifies that term with $\gamma_n$.
The inversion argument applied to $H$ gives \eqref{eq:gammaexponents}.

On $\D$, every positive cube belongs to $\T^{\mathrm{br}}$.
By \eqref{eq:M-N} the weighted rearrangement starts with $j_0$ and
then repeats each $a_k$ exactly $2^d-1$ times, proving \eqref{eq:gamma-rearr}.
For $k=1+\lfloor(n-1)/(2^d-1)\rfloor$, splitting precisely the cubes
with $\J(Q)>a_k$ gives a partition $\mathcal P$ with $\max_{Q\in\mathcal P}\J(Q)\le a_k$ and at
most $1+(2^d-1)(k-1)\le n$ cubes. A maximum below $a_k$ would require
at least $k$ splits and hence more than $n$ partition elements.
\end{proof}

\begin{remark*}[Free knots and dyadic refinement]
For $f(t)=\sqrt t$ on $[0,1]$, the best constant on an interval with
endpoints $a<b$ in the uniform norm has error
$\J_f(I)=(\sqrt b-\sqrt a)/2$. These values sum to $1/2$ over any
partition, so every partition into $n$ intervals has error at least
$1/(2n)$; the free knots $(j/n)^2$ attain this
\cite[\S3.2, pp.~66--67]{DeVore98}. Since $f'\in L^{3/2}(0,1)\subset L\log L(0,1)$,
DeVore's estimate for adaptive dyadic partitions
\cite[\S3.3, equation~(3.35)]{DeVore98} gives $\gamma_n\asymp n^{-1}$,
and \eqref{eq:gamma-rearr} identifies $\gamma_n$ with the $n$th largest
of the values $\J_f(I)$ over all dyadic intervals $I$.
\end{remark*}

For $\T=\D$ and $\dim_\infty(\J)>0$, \eqref{eq:gammaexponents} recovers
\cite[Theorem 1.8]{KNadaptive}. On a general forest, including
$\mathcal S_D$ (compare \cite[Remark 1.1]{KNadaptive}), $\gamma_n$
measures the residual error on $\T$. On the single chain of
Example~\ref{ex:chain} it vanishes for every $n\ge1$.
On a proper subforest it can differ from \cite[(1.4)]{KNadaptive},
since the maximum over stopped cubes omits roots outside the refined family.

\begin{proposition}[Moment identities] \label{cor:gamma-moments}
For real $s>0$, as identities in $[0,\infty]$ with $0^{-s}:=\infty$,
\begin{align}
\Zp(s) & =\sum_{n\ge0}\gamma_n^s,\label{eq:gamma-positive}\\
j^{-s}_{0}+s\Zm(s) & =\sum_{n\ge1}\frac{\gamma^{-s}_{n}}{n(n+1)}.\label{eq:gamma-negative}
\end{align}
For complex $s$, \eqref{eq:gamma-positive} holds if $\Re s>\oh_{\J}$,
and \eqref{eq:gamma-negative} holds if $\Re s<\uh_{\J}$, where $0^{z}:=0$
for $\Re z>0$. At $s=0$, the reciprocal integral satisfies
\begin{equation}
\Zm(0)=\sum_{n\ge1}\frac{\log(j_0/\gamma_n)}{n(n+1)}
\label{eq:gamma-logarithmic}
\end{equation}
as an identity in $[0,\infty]$, with $\log(j_0/0):=\infty$.
Consequently, 
\begin{equation}
\oh_{\J}=\inf\Bigl\{ s>0:\sum_{n\ge1}\gamma^{s}_{n}<\infty\Bigr\},\qquad\uh_{\J}=\sup\Bigl\{ s>0:\sum_{n\ge1}\frac{\gamma^{-s}_{n}}{n(n+1)}<\infty\Bigr\},\label{eq:gamma-moment-orders}
\end{equation}
with $\inf\varnothing:=\infty$ and $\sup\varnothing:=0$. \end{proposition}
\begin{proof}
The weighted series \eqref{eq:zeta-identity} gives \eqref{eq:gamma-positive}.
For the reciprocal transform,
\eqref{eq:threshold-equiv} gives
\[
\frac1{H(x)}=\sum_{n\ge H(x)}\frac1{n(n+1)}
=\sum_{n\ge1}\frac{\1_{\{\gamma_n<x^{-1}\}}}{n(n+1)}.
\]
Integrate against $x^{s-1}\d x$ and use Tonelli for real $s>0$,
or absolute convergence for $0\ne s$ with $\Re s<\uh_\J$.
The $n$th integral runs from $x_*$ to $1/\gamma_n$, with upper
endpoint $\infty$ when $\gamma_n=0$. This gives \eqref{eq:gamma-negative};
integration against $x^{-1}\d x$ gives \eqref{eq:gamma-logarithmic}.
If $s=0$ lies in the reciprocal half-plane, all $\gamma_n>0$ and
\eqref{eq:gamma-negative} reduces to $\sum_{n\ge1}1/(n(n+1))=1$.
Theorem~\ref{thm:abscissa} now gives \eqref{eq:gamma-moment-orders}.
\end{proof}

\subsection{Exact power asymptotics}\label{sec:criteria}

Fix $h>0$. For $\varepsilon>0$ with finite $\Zp(h+\varepsilon),\Zm(h-\varepsilon)$, define
\begin{equation}
\Xi_{\varepsilon}:=\frac{\varepsilon^{2}x^{2\varepsilon}_{*}}{h+\varepsilon}\,\Zp(h+\varepsilon)\,\Zm(h-\varepsilon),\label{eq:Xi}
\end{equation}
and the Abelian limits
\begin{equation}
R_{+}:=\lim_{\varepsilon\downarrow0}\varepsilon\Zp(h+\varepsilon),\qquad R_{-}:=\lim_{\varepsilon\downarrow0}\varepsilon\Zm(h-\varepsilon),\label{eq:resplus}
\end{equation}
when they exist and are finite; then $\Xi_{\varepsilon}\to R_{+}R_{-}/h$.
These real, one-sided limits do not imply meromorphic continuation;
if simple poles at $h$ exist, their residues are $R_+$ and $-R_-$,
respectively. For $\delta$-periodic $\Psi$, write
$\langle\Psi\rangle:=\delta^{-1}\int^{\delta}_{0}\Psi(t)\d t$.

\begin{proposition}[Reciprocity inequality and Abelian limits]
\label{prop:abelian} Let $h>0$.
\begin{enumerate}
\par 
\item[(i)] If $\Xi_{\varepsilon}$ is defined, then $\Xi_{\varepsilon}\ge1$.
Hence $R_{+}R_{-}\ge h$ whenever both Abelian limits exist.
\item[(ii)] Suppose $\delta>0$ and measurable, $\delta$-periodic $\Psi$ satisfy
$0<\inf\Psi\le\sup\Psi<\infty$ and
\begin{equation}
H(\e^{t})=\e^{ht}\bigl(\Psi(t)+o(1)\bigr)\qquad(t\to\infty).\label{eq:periodic-count}
\end{equation}
Then $\uh_{\J}=\oh_{\J}=h$, the Abelian limits exist, and 
\begin{equation}
R_{+}=h\langle\Psi\rangle,\qquad R_{-}=\langle\Psi^{-1}\rangle,\qquad\frac{R_{+}R_{-}}{h}=1+\frac{1}{\langle\Psi\rangle}\left\langle \frac{(\Psi-\langle\Psi\rangle)^{2}}{\Psi}\right\rangle .\label{eq:periodic-product}
\end{equation}
Equality $R_{+}R_{-}=h$ holds exactly when $\Psi\equiv C$, equivalently
$H(x)\sim Cx^h$, for some $C>0$; then $R_+=hC$ and $R_-=C^{-1}$.
\end{enumerate}
\end{proposition}
\begin{proof}
(i) Apply Cauchy--Schwarz to $(H(x)/x^h)^{1/2}$ and its reciprocal
with respect to $x^{-1-\varepsilon}\d x$. This gives
\[
\frac{\Zp(h+\varepsilon)\Zm(h-\varepsilon)}{h+\varepsilon}
\ge\left(\int_{x_*}^{\infty}x^{-1-\varepsilon}\d x\right)^2
=\frac{x_*^{-2\varepsilon}}{\varepsilon^2}.
\]

(ii) The bounds on $\Psi$ give $\uh_{\J}=\oh_{\J}=h$. For every
bounded measurable $\delta$-periodic function $f$, 
\[
\varepsilon\int^{\infty}_{0}\e^{-\varepsilon t}f(t)\d t=\frac{\varepsilon}{1-\e^{-\varepsilon\delta}}\int^{\delta}_{0}\e^{-\varepsilon t}f(t)\d t\longrightarrow\langle f\rangle\qquad(\varepsilon\downarrow0);
\]
changing the lower limit or adding an $o(1)$ term leaves this limit unchanged.
Substitution $x=\e^t$ and application to $\Psi,\Psi^{-1}$ give the first
two identities in \eqref{eq:periodic-product}; the third follows from $\langle(\Psi-\langle\Psi\rangle)^{2}/\Psi\rangle=\langle\Psi\rangle^{2}\langle\Psi^{-1}\rangle-\langle\Psi\rangle$.
Equality holds exactly when $\Psi=C$ almost everywhere. Since
$\e^{ht}\Psi(t)=\lim_{k\to\infty}\e^{-hk\delta}H(\e^{t+k\delta})$ is nondecreasing,
this implies $\Psi\equiv C$, hence $H(x)\sim Cx^h$.
Conversely, this asymptotic and \eqref{eq:periodic-count} imply $\Psi\equiv C$.
\end{proof}

For classical real-variable Tauberian methods, see \cite[Chapters I and IV]{Korevaar}
and \cite[Corollary 2.8]{KNgeom}. The theorem extends to
positive, nondecreasing, locally bounded $H$ on $[x_*,\infty)$, $x_*>0$,
with the same transforms.

\begin{theorem}[Reciprocal Tauberian theorem] \label{prop:reciprocal-tauberian}
Let $h>0$. The following conditions are equivalent:
\begin{enumerate}
\par 
\item[(i)] $\Xi_{\varepsilon}=1+O(\varepsilon)$ as $\varepsilon\downarrow0$;
\item[(ii)] there is $C>0$ such that 
\begin{equation}
I_{C}:=\frac{1}{C}\int^{\infty}_{x_{*}}\frac{(H(x)-Cx^h)^2}{x^{h+1}H(x)}\d x<\infty.\label{eq:reciprocal-integrability}
\end{equation}
\end{enumerate}
In this case $C$ is unique, 
\begin{equation}
H(x)\sim Cx^{h}\qquad(x\to\infty),\label{eq:tauberasym}
\end{equation}
the Abelian limits exist with $R_{+}=hC$ and $R_{-}=C^{-1}$, and
\begin{equation}
\lim_{\varepsilon\downarrow0}\frac{\Xi_{\varepsilon}-1}{\varepsilon}=I_{C}.\label{eq:reciprocal-rate}
\end{equation}
\end{theorem}
\begin{proof}
Put $\varphi(t):=(x_*\e^t)^{-h}H(x_*\e^t)$ for $t>0$, and
\[
\begin{aligned}m_{\varepsilon} & :=\varepsilon\int^{\infty}_{0}\varphi(t)\e^{-\varepsilon t}\d t=\frac{\varepsilon x^{\varepsilon}_{*}}{h+\varepsilon}\,\Zp(h+\varepsilon),\\
m'_{\varepsilon} & :=\varepsilon\int^{\infty}_{0}\frac{\e^{-\varepsilon t}}{\varphi(t)}\d t=\varepsilon x^{\varepsilon}_{*}\,\Zm(h-\varepsilon).
\end{aligned}
\]
Thus $\Xi_\varepsilon=m_\varepsilon m'_\varepsilon$,
$I_C=\int_0^\infty(\varphi-C)^2/(C\varphi)\d t$, and, whenever both means are finite,
\begin{equation}
\frac{\Xi_{\varepsilon}-1}{\varepsilon}=\int^{\infty}_{0}\frac{(\varphi(t)-m_{\varepsilon})^{2}}{\varphi(t)\,m_{\varepsilon}}\,\e^{-\varepsilon t}\d t.\label{eq:reciprocal-defect}
\end{equation}

Assume (i), so both means are finite for small $\varepsilon$ and
\eqref{eq:reciprocal-defect} is bounded. Positivity and monotonicity of $H$
give $0<\alpha\le\varphi\le\beta$ on $[1,2]$, hence the lower bound
$\e^{-2\varepsilon}(\alpha/m_\varepsilon+m_\varepsilon/\beta-2)$ for that integral.
Thus $m_\varepsilon$ stays in a compact subset of $(0,\infty)$.
Along $\varepsilon_j\downarrow0$, pass to a subsequence with $m_{\varepsilon_j}\to C>0$; Fatou's lemma yields
$I_C<\infty$, proving (ii).

Conversely, suppose $I_C<\infty$. Put $f:=\varphi/C$ and
$g:=(f-1)^2/f$, so that $f+1/f=2+g$ and $I_C=\int_0^\infty g(t)\d t$.
The exponential means $u_\varepsilon:=m_\varepsilon/C$ and
$v_\varepsilon:=Cm'_\varepsilon$ are finite and satisfy
\[
u_\varepsilon+v_\varepsilon
=2+\varepsilon\int_0^\infty g(t)\e^{-\varepsilon t}\d t
\le2+\varepsilon I_C.
\]
Consequently,
$1\le\Xi_\varepsilon=u_\varepsilon v_\varepsilon
\le(1+\varepsilon I_C/2)^2$, proving (i).
The sum tends to $2$ and the product to $1$, so $u_\varepsilon,v_\varepsilon\to1$.
In particular $m_\varepsilon\to C$. Fatou's lemma in
\eqref{eq:reciprocal-defect} now gives
\[
 I_C\le\liminf_{\varepsilon\downarrow0}\frac{\Xi_\varepsilon-1}{\varepsilon}
 \le\limsup_{\varepsilon\downarrow0}\frac{\Xi_\varepsilon-1}{\varepsilon}
 \le I_C,
\]
where the last inequality follows from the upper bound on $\Xi_\varepsilon$.

To prove \eqref{eq:tauberasym}, monotonicity of $H$ gives
$f(t+u)\ge\e^{-hu}f(t)$ for $t>0$ and $u\ge0$.
For $\kappa\in(0,1)$ choose $\eta>0$ such that
$\e^{-h\eta}(1+\kappa)\ge1+\kappa/2$ and
$\e^{h\eta}(1-\kappa)\le1-\kappa/2$.
If $f(t)\ge1+\kappa$, then $f\ge1+\kappa/2$ on $[t,t+\eta]$;
if $f(t)\le1-\kappa$ and $t>\eta$, then $f\le1-\kappa/2$ on $[t-\eta,t]$.
Either case gives $g\ge\kappa^2/8$ on an interval of length $\eta$
in $[t-\eta,\infty)$, contradicting $\int_{t-\eta}^\infty g(v)\d v\to0$ for large $t$.
Thus $f\to1$, proving \eqref{eq:tauberasym} and uniqueness of $C$;
Proposition~\ref{prop:abelian} gives $R_+=hC$ and $R_-=C^{-1}$.
\end{proof}

For stopping counts, \eqref{eq:threshold-equiv} and Proposition~\ref{prop:gamma-exact}
make \eqref{eq:tauberasym} equivalent to $\gamma_n\sim(C/n)^{1/h}$.

\begin{corollary}[Matching leading terms] \label{cor:reciprocal-principal-parts}
Let $h,C>0$. If, as $\varepsilon\downarrow0$, 
\begin{equation}
\frac{\Zp(h+\varepsilon)}{h+\varepsilon}=\frac{C}{\varepsilon}+O(1),\qquad\Zm(h-\varepsilon)=\frac{C^{-1}}{\varepsilon}+O(1),\label{eq:reciprocal-principal-parts}
\end{equation}
then the conditions of Theorem~\ref{prop:reciprocal-tauberian} hold
with this constant $C$. \end{corollary}
\begin{proof}
Since $x^{2\varepsilon}_{*}=1+O(\varepsilon)$, \eqref{eq:reciprocal-principal-parts}
gives $\Xi_{\varepsilon}=1+O(\varepsilon)$ and $R_{+}=hC$. 
\end{proof}

In particular, \eqref{eq:reciprocal-principal-parts} holds if
$\uh_\J=\oh_\J=h$ and $\Zp(s)/s-C/(s-h)$ and
$\Zm(s)-C^{-1}/(h-s)$ extend holomorphically to a neighborhood of
$s=h$.

\begin{remark}[Comparison with complex Tauberian theorems] \label{rem:ikehara}
Suppose $h>0$ and $\Zp$ converges for $\Re s>h$. If
$\Zp(s)-\rho_0/(s-h)$ extends continuously to $\Re s\ge h$ for some
$\rho_0>0$, Wiener--Ikehara \cite[Chapter~III, Theorem~4.2]{Korevaar}
gives $H(x)\sim(\rho_0/h)x^h$. More generally, fix $\delta>0$ and set
$s_k:=h+2\pi\mathrm{i}k/\delta$ for $|k|\le m$.
If $\Zp(s)-\sum_{|k|\le m}\rho_k/(s-s_k)$ extends holomorphically to a
neighborhood of $\{\Re s\ge h\}$, with $\rho_0>0$, then
\cite[Corollary~6.2]{ReveszDeRoton} gives \eqref{eq:periodic-count} with
\[
\Psi(t)=\sum_{|k|\le m}\frac{\rho_k}{s_k}\e^{2\pi\mathrm{i}kt/\delta}.
\]
By \cite[Theorem~5.4]{DebruyneVindas}, local pseudofunction boundary
behavior of this difference on $\Re s=h$ suffices. This means that its distributional
boundary values agree locally with the Fourier transform of a bounded
function vanishing at infinity. These results use boundary data on
$\Re s=h$; Theorem~\ref{prop:reciprocal-tauberian} uses only real arguments.
The real-variable Laplace--Stieltjes theorem \cite[Theorem 2.1]{KeveiLogPeriodic}
allows discontinuous log-periodic profiles, with geometric-subsequence
convergence at continuity points. \end{remark}

\begin{remark}[Sharpness] \label{rem:sharpness} For general $H$ as in the
extension of Theorem~\ref{prop:reciprocal-tauberian} noted before it,
set $x_*=1$.
\begin{enumerate}
\par 
\item[(a)] The condition $\Xi_{\varepsilon}\to1$ does not imply \eqref{eq:tauberasym}.
For $h=1$ let $H_{0}(x):=\max\bigl\{ x,\,2\exp\bigl(\lfloor\sqrt{\log x}\rfloor^{2}\bigr)\bigr\}$
for $x\ge1$. Then $H_0$ is nondecreasing and $\varphi_0(t):=\e^{-t}H_0(\e^t)\in[1,2]$
equals $1$ outside
$[n^{2},n^{2}+\log2)$, $n\in\N_{0}$. Since $\varepsilon\sum_{n\ge1}\e^{-\varepsilon n^{2}}=O(\sqrt{\varepsilon})$,
we have $R_{+}=R_{-}=1$ and $\Xi_{\varepsilon}\to1$, although $\varphi_{0}(n^{2})=2$
for all $n$.
\item[(b)] Condition (i) of Theorem~\ref{prop:reciprocal-tauberian} is not
necessary for \eqref{eq:tauberasym}. Let $H_{1}(x):=x^{h}(1+(\log x)^{-1/4})$
for $x\ge x_{1}$ and $H_{1}(x):=H_{1}(x_{1})$ for $1\le x<x_{1}$,
with $x_1$ large enough for monotonicity. Although $H_1(x)\sim x^h$,
the integrand in \eqref{eq:reciprocal-integrability} for $C=1$ is
asymptotic to $(\log x)^{-1/2}x^{-1}$, so $I_1=\infty$.
Any constant in (ii) would equal $\lim H_1(x)/x^h=1$; thus (ii) fails.
\end{enumerate}
\end{remark}

\subsection{Multiplicative and smooth-density models}\label{sec:models}

In both examples below, $\T=\D$.

\begin{example}[Multiplicative model]
\label{ex:multiplicative} Label children by $1,\ldots,2^d$ and let
$Q_\omega$ have address $\omega\in\{1,\ldots,2^d\}^n$.
For $r_1,\ldots,r_{2^d}\in(0,1)$, put
\[
\J(Q_{\omega}):=\prod^{n}_{j=1}r_{\omega_{j}},\qquad\J(\Q):=1,
\]
and choose $h>0$ with $\sum_{i=1}^{2^d}r_i^h=1$.
Summing generations in \eqref{eq:fullzeta} gives
\begin{equation}
\Zp_{\J}(s)=1+\frac{2^{d}-1}{1-\sum_{i}r^{s}_{i}}\qquad(\Re s>h).\label{eq:multstopzeta}
\end{equation}
Put $\lambda_i:=-\log r_i$, $p_i:=r_i^h$,
$\bar\lambda:=\sum_i p_i\lambda_i$ and $\sigma:=\sum_i p_i\delta_{\lambda_i}$.
For its renewal measure $U:=\sum_{n\ge0}\sigma^{*n}$, \eqref{eq:M-N} gives
\[
\e^{-ht}H(\e^{t})=\e^{-ht}+(2^{d}-1)\int_{[0,t]}\e^{-h(t-y)}\d U(y)\qquad(t>0).
\]
If the additive group generated by the $\lambda_i$ is dense in $\R$
(the non-arithmetic case), the key renewal theorem
\cite[Chapter~XI, \S1, p.~363]{Feller}, applied to the integrable
decreasing kernel $t\mapsto\e^{-ht}$ on $[0,\infty)$, gives
\begin{equation}
H(x)\sim Cx^{h},\qquad C:=\frac{2^{d}-1}{h\bar{\lambda}}.\label{eq:renewalnonlat}
\end{equation}
If the group is $\delta\mathbb Z$ ($\delta>0$, the arithmetic case),
the arithmetic renewal theorem \cite[Chapter~XI, \S1, (1.9)]{Feller}
gives $U(\{j\delta\})\to\delta/\bar\lambda$ as $j\to\infty$.
Summing the geometric series
gives \eqref{eq:periodic-count} with
\begin{equation}
\Psi(t):=\frac{(2^{d}-1)\delta}{\bar{\lambda}(1-\e^{-h\delta})}\,\e^{-h(t-\delta\lfloor t/\delta\rfloor)}.\label{eq:renewallat}
\end{equation}
In both cases the partition entropy is $h_\J=h$. By \eqref{eq:multstopzeta}, $\Zp_\J$
continues meromorphically with a simple pole at $h$ and residue
$R_+=(2^d-1)/\bar\lambda$. Proposition~\ref{prop:abelian} gives
$R_+R_-/h=1$ in the non-arithmetic case. In the arithmetic case,
$\Zp_\J$ has further poles on $\Re s=h$ and
\begin{equation}
\frac{R_{+}R_{-}}{h}=\langle\Psi\rangle\langle\Psi^{-1}\rangle=\left(\frac{\e^{h\delta/2}-\e^{-h\delta/2}}{h\delta}\right)^{2}>1.\label{eq:lattice-product}
\end{equation}
See \cite{LapidusFrankenhuijsen} for related renewal arguments for fractal strings.

In the homogeneous case $r_{1}=\cdots=r_{2^{d}}=:r$ we have $\delta=-\log r$,
$h=d\log2/\delta$ and $H(x)=2^{d(\lfloor(\log x)/\delta\rfloor+1)}$
for $x>1$. Finally, $H_{c\J}(x)=H_{\J}(cx)$ for $c>0$, so that
$\Xi_{\varepsilon}$ is invariant under the scaling $\J\mapsto c\J$. 
\end{example}

For Lebesgue measure on $[0,1]$ and $\J(I)=|I|^2$,
Example~\ref{ex:multiplicative} ($d=1$, $r=1/4$, $h=1/2$) gives
$H(x)=2^{\lfloor\log_4x\rfloor+1}$ and
$\lim_{\varepsilon\downarrow0}\Xi_\varepsilon=1/(2(\log2)^2)>1$.
Thus Theorem~\ref{prop:reciprocal-tauberian} does not apply to this
model: the normalized product detects the persistent dyadic oscillation.
The next example satisfies its conditions.
\begin{example}[A smooth density]
\label{ex:recursive-tauberian} Let $d=1$ and write
$I_m:=[k2^{-j},(k+1)2^{-j})$, $m=2^j+k$, $0\le k<2^j$,
with the right-endpoint convention of Section~\ref{sec:introduction};
its children are $I_{2m},I_{2m+1}$.
For $\d\mu(y)=2(1+y)^{-2}\d y$ on $[0,1]$ and
$\J(I):=\mu(I)|I|$, we have
\[
\mu(I_{m})=\frac{2^{j+1}}{m(m+1)},\qquad\J(I_{m})=\frac{2}{m(m+1)},
\]
so $\dim_\infty(\J)=2$ and $j_0=x_*=1$. Since $\J(I_m)$ decreases
with $m$, \eqref{eq:gamma-rearr} gives $\gamma_n=\J(I_n)=2/(n(n+1))$
for $n\ge1$, while $\gamma_0=j_0=1$.
For $S(s):=\sum_{m\ge1}(m(m+1))^{-s}$, $s>1/2$,
Proposition~\ref{cor:gamma-moments} yields
\[
\Zp_{\J}(s)=1+2^{s}S(s)\quad(s>1/2),\qquad s\Zm_{\J}(s)=2^{-s}S(1-s)-1\quad(0<s<1/2).
\]
Since $(m(m+1))^{-1/2-\varepsilon}-m^{-1-2\varepsilon}=O(m^{-2})$
uniformly in $\varepsilon\in(0,1/4]$, we have $S(1/2+\varepsilon)=(2\varepsilon)^{-1}+O(1)$.
Hence, with $h=1/2$, 
\[
\frac{\Zp_{\J}(h+\varepsilon)}{h+\varepsilon}=\frac{\sqrt{2}}{\varepsilon}+O(1),\qquad\Zm_{\J}(h-\varepsilon)=\frac{1}{\sqrt{2}\,\varepsilon}+O(1).
\]
By Corollary~\ref{cor:reciprocal-principal-parts}, $\Xi_{\varepsilon}=1+O(\varepsilon)$,
$H(x)\sim\sqrt{2x}$ and $R_+=R_-=2^{-1/2}$.
Alternatively, \eqref{eq:M-N} gives the exact formula
$H(x)=1+\lfloor(\sqrt{1+8x}-1)/2\rfloor$ for $x>1$. 
\end{example}

\subsection*{Funding Information}
The first author acknowledges support from the Deutsche Forschungsgemeinschaft
(DFG, German Research Foundation) through project L3 of the Collaborative
Research Center TRR 181 \emph{Energy Transfers in Atmosphere and Ocean},
grant no.~274762653.

\microtypesetup{expansion=false}

\end{document}